\documentclass[12pt,reqno]{amsart}

\usepackage{hyperref}

\usepackage[headsep=30pt,footskip=30pt,twoside=false,bottom=2.5cm]{geometry}
\usepackage{amsthm}
\usepackage[numbers]{natbib}
\usepackage[all]{xy}
\usepackage{amssymb}
\usepackage{amsmath}
\usepackage{amsthm}
\usepackage{amsfonts}
\usepackage{tikz-cd}
\xymatrixcolsep{2cm}
\usepackage{mathrsfs}

\numberwithin{equation}{section}

\allowdisplaybreaks[1]

\usepackage{etoolbox}

\makeatletter

\patchcmd{\thesubsection}{\arabic}{\arabic}{}{}

\patchcmd{\@seccntformat}{\@secnumfont}{%
\@secnumfont\expandafter\protect\csname format#1\endcsname}{}{}

\patchcmd{\@startsection}{\@afterindenttrue}{\@afterindentfalse}{}{}

\patchcmd{\subsection}{-.5em}{.3\linespacing}{}{}

\makeatother

\theoremstyle{plain}

\newtheorem{theorem}{Theorem}[section]
\newtheorem{question}[theorem]{Question}

\newtheorem{proposition}[theorem]{Proposition}

\newtheorem{lemma}[theorem]{Lemma}

\newtheorem{corollary}[theorem]{Corollary}

\newtheorem{definition}[theorem]{Definition}

\newtheorem{example}[theorem]{Example}

\newtheorem{remark}[theorem]{Remark}

\newcommand{\Hom}[3][]{\ensuremath{\mathrm{Hom}_{#1} (#2, #3)}}

\newcommand{\Ker}[1]{\ensuremath{\mathrm{Ker} (#1)}}

\newcommand{\Img}[1]{\ensuremath{\mathrm{Im} (#1)}}

\newcommand{\cat}[1]{\ensuremath{\mathcal{#1}}}

\newcommand{\End}[2][]{\ensuremath{\mathrm{End}_{#1} (#2)}}

\newcommand{\at}[2][]{\ensuremath{\mathrm{at}_{#1} (#2)}}

\newcommand{\C}{\ensuremath{\mathbb{C}}}

\newcommand{\struct}[1]{\ensuremath{\mathcal{O}_{#1}}}

\newcommand{\HOM}[3][]{%
\ensuremath{\mathcal{H}\mathit{om}_{#1}(#2,\, #3)}}

\newcommand{\coh}[3]{\ensuremath{\mathrm{H}^{#1}(#2,\,#3)}}

\renewcommand{\bar}[1]{\ensuremath{\overline{#1}}}

\begin{document}
\title{Lie algebroid connections on curves in arbitrary characteristic}

\author[P.R. Rai]{Priyanshu Ranjan Rai}

\address{Department of Mathematical Sciences, Indian Institute of Technology (BHU), Varanasi 221005, India}

\email{priyanshuranjanrai.rs.mat23@itbhu.ac.in}

\author[A. Singh]{Anoop Singh}

\address{Department of Mathematical Sciences, Indian Institute of Technology (BHU), Varanasi 221005, India}

\email{anoopsingh.mat@iitbhu.ac.in}


\begin{abstract}
     Let $k$ be a field and let $X$ be a geometrically connected smooth projective curve over $k$. Given a Lie algebroid $(V,\phi)$ on $X$, we study the existence of $(V,\phi)$--connections on algebraic vector bundles over $X$. When $k$ is perfect, we establish a criterion for the existence of $(V, \phi)$--connection over $X$.   Over an arbitrary field, we give a criterion for an algebraic vector bundle to admit a $(V,\phi)$--connection in terms of an ideal of its endomorphism algebra determined by the anchor map $\phi$. We also show that this ideal detects the split or nonsplit nature of the Lie algebroids. Finally, over an arbitrary field, we  obtain a sufficient condition for the existence of a $(V,\phi)$--connection preserving a given filtration and inducing prescribed $(V, \phi)$--connections on its successive quotients.
\end{abstract}
\maketitle

 \section{Introduction}
Connections on vector bundles are central to both differential and algebraic geometry, providing a way to study geometric invariants. In many geometric settings, the tangent bundle alone does not adequately capture the structures that control the geometry. This motivates the introduction of Lie algebroids, which provide a unified framework encompassing tangent bundles and important examples such as integrable distributions,  logarithmic, and meromorphic tangent bundles. The notion of a Lie algebroid (see Definition~\ref{def:1}) was introduced
by J. Pradines \cite{Pr66,Pr67} in the study of differential groupoids. They have since been studied extensively in various settings, including the smooth, holomorphic, and
algebraic categories; see, for example, \cite{DO, ABKS25, BKS, BMRT, BR,FL02, LSX, MC95, To11, To12}.

Given a Lie algebroid $(V,\phi)$ over a variety $Z$, a $(V, \phi)$--connection on a vector bundle $E\longrightarrow Z$ is obtained by replacing ordinary derivations along vector fields with derivations along sections of $V$.  For suitable choices of the Lie algebroid $(V, \phi)$, Higgs bundles \cite{Hi87,Si92}, twisted Higgs bundles \cite{Ni91,GGN}, logarithmic connections \cite{De06,Ni93}, meromorphic connections \cite{Bo07,BS}, and a broad class of Simpson's $\Lambda$-modules \cite{Si94, To11, To12} can all be interpreted as Lie algebroid connections.

Although every smooth vector bundle over a $C^\infty$--manifold
admits a Lie algebroid connection, the existence problem is considerably
more subtle in the holomorphic and algebraic settings.

Let $C$ be a compact connected Riemann surface. A classical theorem of
Atiyah \cite{At57} and Weil \cite{We38}, commonly known as the
\emph{Atiyah--Weil criterion} \cite{BR08}, states that a holomorphic vector bundle
on $C$ admits a holomorphic connection if and only if each
indecomposable component of the vector bundle has degree zero.
 This criterion was subsequently
generalized to smooth projective curves over an \emph{infinite perfect field}
by Biswas--Subramanian \cite{BS06}, and to arbitrary \emph{perfect fields} by
Biswas \cite{Bi05}. Manikandan--Singh \cite{MS22} obtained an analogous
criterion over perfect fields for logarithmic connections with prescribed
rigid residues.

 Alfaya--Biswas--Kumar--Singh \cite{ABKS25} gave a criterion for the existence of holomorphic Lie algebroid connections on  a compact connected Riemann surface $C$, based on whether the Lie algebroid is split or nonsplit. They showed that, in the nonsplit case, every holomorphic vector bundle on $C$ admits a holomorphic Lie algebroid connection. In the split case, a holomorphic vector bundle $E$ admits such a connection if and only if each indecomposable component of $E$ has degree zero.

The purpose of this article is to study the existence of Lie algebroid connection on algebraic vector bundles in arbitrary characteristic. More precisely, we work in the following setting. Let $k$ be a field, and let $X$ be a geometrically connected smooth projective curve over $k$. We denote the characteristic of $k$ by $\mathrm{char}(k)$.

The article is organized as follows. We study the existence
problem separately for split and nonsplit Lie algebroids (see Definition \ref{def1}).

In Section~\ref{LAC}, we recall the standard definition of a Lie
algebroid and Lie algebroid connection (see Definition~\ref{def:V-connection}) on smooth projective curves over an arbitrary field.
In Section~\ref{$V$--jet-bundle}, we develop the theory of $V$--jet bundles and the $V$--Atiyah exact sequence associated with an algebraic vector bundle $E$ over a smooth projective curve defined over an arbitrary field $k$. We characterize $(V,\phi)$--connections in terms of splittings of the $V$--Atiyah exact sequence and of the first order $V$--jet bundle exact sequence (see Proposition~\ref{equi}).

In Section~\ref{split-V-connection},  we prove the main theorem of the paper, stated below. The split case is established in Proposition~\ref{prop:split}, while the nonsplit case is treated in Theorem~\ref{the:nonsplit}.
\begin{theorem}
    \label{thm:main-01}
    Let $k$ be a perfect field, and let $X$ be a geometrically connected smooth projective curve over $k$. Let $E$ be a vector bundle over $X$.
\begin{enumerate}
    \item Let $(V, \phi)$ be a split Lie algebroid over $X$.
    \begin{enumerate}
        \item Suppose $\mathrm{char}(k) = 0$. Then $E$ admits a  $(V, \phi)$--connection if and only if  the degree of each indecomposable component of $E$ is zero.
\item Suppose $\mathrm{char}(k) = p > 0$ and the rank of each indecomposable component of $E$ is not divisible by $p$. Then $E$ admits a  $(V, \phi)$--connection if and only if the degree of  each indecomposable component of $E$ is a multiple of $p$.
    \end{enumerate}

    \item Let $(V, \phi)$ be a nonsplit Lie algebroid over $X$.
    \begin{enumerate}
\item Suppose $\mathrm{char}(k) = 0$. Then $E$ admits a  $(V, \phi)$--connection.
\item Suppose $\mathrm{char}(k) = p > 0$ and the rank of each indecomposable component of $E$ is not divisible by $p$. Then $E$ admits a  $(V, \phi)$--connection.
\end{enumerate}

\end{enumerate}
\end{theorem}

In the split case, Theorem~\ref{thm:main-01}(1) is a consequence of \cite[Theorem~4.1]{BS06} and \cite[p.~86, Theorem~2.3]{Bi05} together with  Remark \ref{rem:1} \eqref{U-L}. For nonsplit Lie algebroids, we first prove Theorem~\ref{thm:main-01}(2) when $k$ is algebraically closed (see Theorem~\ref{thm:k-alg-cl}), which is an analogue of \cite[Theorem~4.3]{ABKS25} in arbitrary characteristic, and then deduce the case of a perfect field by base change to an algebraic closure $\bar{k}$ of $k$. A crucial step is the following observation on base change (see Theorem~\ref{lem:components}): if $k$ is perfect and $E$ is an indecomposable vector bundle over $X$, then the indecomposable components of the pullback of $E$ to $X\times_k\bar{k}$ all have the same rank and the same degree.

The condition on the ranks in Theorem~\ref{thm:main-01}(2)(b) is sufficient but not necessary (see Example~\ref{ex:converse}). To obtain a condition that is both necessary and sufficient, in Section~\ref{sec:iff} we prove a criterion (see Lemma~\ref{thm:criterion} and Theorem~\ref{cor:criterion-general}) for the existence of $(V,\phi)$-connections that holds over an arbitrary field $k$ and is formulated in terms of the following ideal. For a vector bundle $E$ over $X$, let
$$
\mathscr{I}_{E,V}\subset\coh{0}{X}{\End{E}}
$$
be the image of the homomorphism $\coh{0}{X}{\End{E}\otimes V\otimes\Omega^1_X}\to\coh{0}{X}{\End{E}}$ induced by $\phi\otimes{\rm Id}_{\Omega^1_X}:V\otimes\Omega^1_X\to TX\otimes\Omega^1_X=\struct{X}$; it is an ideal of $\coh{0}{X}{\End{E}}$ (see \eqref{eq:IE}).

We prove the following (see Lemma~\ref{thm:criterion} and Theorem~\ref{cor:criterion-general}).
\begin{theorem}
\label{thm:main-02}
Let $k$ be a field, $X$ a geometrically connected smooth projective curve over $k$, $(V,\phi)$ a Lie algebroid over $X$. Let $E$ be a vector bundle over $X$ with Krull--Remak--Schmidt decomposition $E=\bigoplus_{i=1}^{n}E_i$ .  Set
$$
\label{def:J}
J\,:=\,\bigl\{\,i\in\{1,\ldots,n\}\;\big|\;{\rm Id}_{E_i}\in\mathscr{I}_{E_i,V}\,\bigr\}.
$$
Then $E$ admits a $(V,\phi)$--connection if and only if $E_i$ admits a usual connection for every $i\in J$.

\end{theorem}

It is important to note that $J$ in \eqref{def:J} can be a proper subset of $\{1,2,\dots,n\}$; in particular if $J$ is an empty set, then $E$ always admits a $(V,\phi)$--connection, and if $J$ is exactly $\{1,2,\dots,n\}$, then $E$ admits $(V,\phi)$--connection if and only if $E$ admits a usual connection (see Corollary \ref{cor:criterion-general}).

Theorem~\ref{thm:main-02} complements Theorem~\ref{thm:main-01} while Theorem~\ref{thm:main-01} gives explicit conditions in terms of rank and degree of $E$. Theorem~\ref{thm:main-02} holds over an arbitrary field and is formulated in terms of the ideal $\mathscr{I}_{E,V}$, which depends on the anchor map and on the global endomorphisms of $E$.
In some cases ideal $\mathscr{I}_{E,V}$ detects whether $(V,\phi)$ is split or nonsplit (see Theorem~\ref{thm:IE-split} and Corollary~\ref{split:cri}).

\begin{theorem}
\label{thm:intro-split}
Let $k$ be a field, $X$ a geometrically connected smooth projective curve over $k$, $(V,\phi)$ a Lie algebroid over $X$ and $E$ a vector bundle over $X$ whose rank is nonzero in $k$. Then ${\rm Id}_E\in\mathscr{I}_{E,V}$ if and only if $(V,\phi)$ is split.
\end{theorem}

Finally, in Section~\ref{filt-V-conn}, we study the existence of $(V,\phi)$--connections on filtered vector bundles  on geometrically connected smooth projective curves over an arbitrary field (need not be perfect) that preserve the filtration and induce prescribed $(V,\phi)$--connections on the associated graded pieces. More precisely, we address the following extension problem.
\begin{question}
\label{question:1} Let $k$ be a field, $X$ a geometrically connected smooth projective curve over $k$ and $(V,\phi)$ a Lie algebroid on $X$. Let $E$ be a vector bundle on $X$ equipped with a filtration by subbundles
\begin{equation}\label{filter}
0=E_0\subset E_1\subset\cdots\subset E_{n-1}\subset E_n=E.
\end{equation}
For each $i =  1,2,\ldots,n$, let $\nabla_i$ be a $(V,\phi)$--connection on the quotient bundle $E_i/E_{i-1}$. Does there exist a $(V,\phi)$--connection $\nabla$ on $E$ such that
\begin{enumerate}
\item $\nabla$ preserves each subbundle $E_i$, and
\item the induced $(V,\phi)$--connection on $E_i/E_{i-1}$ coincides with the prescribed connection $\nabla_i$?
\end{enumerate}
\end{question}
To address this question, we introduce the  notion of generalized Lie algebroid connections, which is defined over an arbitrary field, and the associated generalized Lie algebroid Atiyah bundle (see Subsection~\ref{gLac}). We show that Question~\ref{question:1} has an affirmative answer provided
$$
\coh{0}{X}{(\End{E}/\mathrm{End}^{\mathcal{F}}(E)) \otimes \Omega^1_X \otimes V} = 0,
$$
where $\mathrm{End}^{\mathcal{F}}(E)\subset\End{E}$ is the subbundle of filtration preserving endomorphisms (see Theorem~\ref{theo-filtr-preser}). Biswas-Heu \cite[Corollary 2.2]{BH13}, \cite[Theorem 3.1]{BH14} addressed the related extension problem for holomorphic and meromorphic connections on filtered vector bundles over compact Riemann surfaces. In our setting, they occur naturally as a special case of Lie algebroid connections, and Theorem~\ref{theo-filtr-preser} recovers their results (see Remark~\ref{fil:remark}).

 \section{Lie algebroid connection}
 \label{LAC}
 Throughout the paper, $k$ is a field and $X$ is a geometrically connected smooth projective curve over $k$; any further assumption on $k$ is stated explicitly. The tangent bundle of $X$ will be denoted by $TX$ while the cotangent bundle of $X$ will be denoted by $\Omega^1_X$.

\begin{definition}
\label{def:1}
A Lie algebroid on $X$ over $k$ is a triple $ \left( V, \,[\cdot \,, \, \cdot],\, \phi \right)$ consisting of
\begin{enumerate}
\item an algebraic vector bundle $V$over $X$,
\item a $k$-bilinear pairing called the {\bf Lie bracket} given by a sheaf homomorphism
$$
[\cdot \,,\, \cdot] \,\,:\,\, V\otimes_{ k} V \,\, \longrightarrow\,\, V
$$
such that $[s,\, t]\,=\, -[t,\, s]$ and $[[s,\, t],\, u]+[[t,\, u],\, s]+[[u,\, s],\, t]\,=\, 0$
for all locally defined sections $s,\, t,\, u$ of $V$,

\item an ${\mathcal O}_X$--linear homomorphism $\phi\, :\, V\, \longrightarrow\, TX$ called the {\bf anchor map} of the Lie algebroid such that
$$
\phi([s,\, t])\,=\, [\phi(s),\, \phi(t)],
$$
for all locally defined  sections $s,\, t$ of $V$, and
$$[fs,\, t]\,=\, f[s,\, t]-\phi(t)(f)s$$ for all locally defined  sections $s,\, t$ of $V$ and for
all locally defined regular function $f$ on $X$.
\end{enumerate}
\end{definition}

For notational convenience, we just write $V$ or $(V, \phi)$ for the Lie algebroid $(V, \,[\cdot \,, \, \cdot],\, \phi)$. 
From the above Definition \ref{def:1}, it is clear that the space of sections of $V$ admits a Lie algebra
structure over $k$. The rank and degree of the Lie algebroid $V$ are,  respectively, 
the rank and degree of $V$, and are respectively denoted by ${\rm rk}{V}$ and $\deg{V}$. 
\smallskip\noindent
\begin{example} \mbox{}
\label{exmp:1}
    \begin{enumerate} 
        \item \label{ex:1a} 
        A natural example of a Lie algebroid is the tangent bundle $TX$, equipped with the usual Lie bracket of vector fields and anchor map $\phi={\rm Id}_{TX}$; this is called the {\bf tangent Lie algebroid} on $X$.  

\item \label{ex:1a.1}
If we take $\phi = 0$ and    $[\cdot \,,\, \cdot] = 0$, we get the trivial Lie algebroid $(V, 0, 0)$.

\item \label{ex:1b} We have other examples like logarithmic and meromorphic Lie algebroids described as follows:
Let $S = \{x_1, \ldots, x_m\}$ be a finite subset of $X$ and consider the effective divisor $\mathbb{S} := \sum_{i = 1}^m n_i x_i$ with $n_i \geq 1$. Consider the line bundle $$TX(-\mathbb{S}) := TX \otimes \struct{X}(-\mathbb{S}) \, \subset \, TX$$ over $X$.
 Note that the space of sections
of $TX(-\mathbb{S})$ forms a Lie subalgebra of the space of sections of $TX$ with respect to the bracket on the vector fields. Take the anchor map to be the inclusion map $$\phi_S : TX(-\mathbb{S}) \hookrightarrow 
TX .$$ Then  $(TX(-\mathbb{S}) , \, \phi_S  )$ is a {\bf meromorphic Lie algebroid } on $X$, and is called a {\bf logarithmic Lie algebroid} if $n_i = 1$ for all $i = 1, \ldots, m$.
\item \label{ex:1c} Let $\cat{F}_X \subset TX$ be a {\bf foliation} on $X$. Then, $\cat{F}_X$ forms a Lie algebroid with respect to the restriction of the Lie bracket on $TX$ and the inclusion map as the anchor map. 

\item \label{ex:1d} Let $E$ be a vector bundle over $X$. The Atiyah bundle $\mathrm{At}(E)$ (see \eqref{atiyah} below), with the commutator of differential operators as bracket and the symbol map as anchor map, is a Lie algebroid, called the {\bf Atiyah algebroid} of $E$.

    \end{enumerate}
\end{example}

Given a Lie algebroid $(V, \phi)$ on $X$, let
\begin{equation}
\label{dual}
   \phi^* : \Omega^1_X  \rightarrow V^* 
\end{equation}
be the dual of the anchor map $\phi$.  Define a  $k$-derivation $d_V : \mathcal{O}_X \to V^*$  by
\begin{align}\label{eq:1}
    d_V = \phi^* \circ d, 
\end{align}
where $d : \mathcal{O}_X \to \Omega^1_X$ is the universal derivation.

\begin{definition} Let $E$ be a vector bundle over $X$. 
\label{def:V-connection}
A {\bf Lie algebroid connection} or $(V, \phi)$--connection on $E$ is a $k$--linear map 
$$
\nabla: E \longrightarrow E\otimes V^*
$$ 
satisfying the Leibniz rule
\begin{equation}
\label{Leibniz}
    \nabla(gs) = g\nabla(s) + s\otimes d_V g
\end{equation}
for all locally defined section $s$ of $E$ and for all locally defined regular function $g$ on $X$, where $d_V$ is the $k$-derivation defined in \eqref{eq:1}.
\end{definition}
When $(V,\phi)=(TX,{\rm Id}_{TX})$, a $(TX,{\rm Id}_{TX})$--connection on $E$ is precisely a connection on $E$ in the usual sense; we call it a \emph{usual connection}.

\section{\texorpdfstring{$V$}{V}--jet bundles and the \texorpdfstring{$V$}{V}--Atiyah exact sequence}
\label{$V$--jet-bundle}
In this section, we develop the theory of Lie algebroid jet bundles and the Lie algebroid Atiyah sequence associated with vector bundles on $X$.  Unless stated otherwise, $(V,\phi)$ denotes a Lie algebroid on $X$ (see Definition~\ref{def:1}) and $E$ denotes a vector bundle on $X$.

Consider the following $k$-module:
 \begin{equation}
     \label{eq:jet}
     J^1_{V}(E) := E\oplus(E\otimes V^*)
 \end{equation}
 We can equip $J^1_{V}(E)$ with two $\struct{X}$-module structures, the first is coordinate-wise $$ f \cdot (s, \sigma) := (f s, f  \sigma),$$
and the second is given by
\begin{equation}
\label{eq:mult}
f \cdot (s, \sigma) := (f s, f \sigma + s \otimes d_{V}f) 
\end{equation}
where $s$ is a local section of $E$, $f$ is a local section of $\struct{X}$ and $\sigma$ is a local section of $E\otimes V^*$.  The $k$-module $J^1_{V}(E)$ equipped with the $\struct{X}$-module structure in \eqref{eq:mult} is called the {first order $V$--jet bundle} associated with $E$. Then, the first order $V$--jet bundle $J^1_{V}(E)$ fits into  the following short exact sequence of $\struct{X}$-modules,
\begin{equation}
\label{eq:2}
0\longrightarrow E\otimes V^* \xrightarrow{\iota_E} J^1_{V}(E)\xrightarrow{p_E} E\longrightarrow 0,
\end{equation}
where $\iota_E$ and $p_E$ are the canonical inclusion and projection, respectively. We call \eqref{eq:2}, first order $V$--jet bundle exact sequence of E.
Note that, in general, the short exact sequence in \eqref{eq:2} need not split as a sequence of $\struct{X}$-modules.  We will see that the splitting of \eqref{eq:2} is equivalent to the fact that $E$ admits a $(V,\phi)$--connection.

Next, we introduce the $V$--Atiyah exact sequence of $E$, which gives another description of $(V,\phi)$--connections. Consider the first order symbol exact sequence
\begin{equation}
\label{atiya}
0 \longrightarrow \operatorname{End}(E) \longrightarrow \operatorname{Diff}^{1}(E,E) \xrightarrow{\sigma }
\End{E}\otimes TX \longrightarrow 0, 
\end{equation}
where $\operatorname{Diff}^{1}(E,E)$ is the sheaf of differential operators of order one on $E$. We recall that the Atiyah bundle $\mathrm{At}(E)$ (see \cite{At57}) associated to $E$ is given by 
$$
\mathrm{At}(E) := \sigma^{-1}\bigl({\rm Id}_{E} \otimes TX\bigr)
\subset \operatorname{Diff}^{1}(E,E).
$$
Thus, the short exact sequence \eqref{atiya} gives an exact sequence
\begin{equation}
\label{atiyah}
0 \longrightarrow \operatorname{End}(E) \longrightarrow \mathrm{At}(E)
\xrightarrow{ \sigma } TX \longrightarrow 0 ,
\end{equation}
which is called the Atiyah exact sequence of $E$.
An algebraic connection on $E$ is an $\struct{X}$-module homomorphism
$h : TX \longrightarrow \mathrm{At}(E)$ such that $\sigma \circ h = {\rm Id}_{TX}$, where $\sigma$ is the symbol 
homomorphism in \eqref{atiyah}.

Consider the fibre product
\begin{equation}
\label{eq:V-atiyah}
\mathcal{A}_V(E) := \mathrm{At}(E) \times_{TX} V,
\end{equation}
with respect to  the symbol map in \eqref{atiyah} of the Atiyah algebroid
$\sigma : \mathrm{At}(E) \to TX$ and the anchor map $\phi : V \to TX$ of the Lie algebroid $(V,[\cdot,\cdot],\phi)$ over $X$. 
Note that  $\mathcal{A}_V(E)$ in \eqref{eq:V-atiyah} is a vector bundle over $X$ equipped with a natural projection 
$\sigma_1 : \mathcal{A}_V(E) \longrightarrow V$. 
Since the symbol morphism $\sigma$ in \eqref{atiyah} is surjective, the natural projection $\sigma_1 : \mathcal{A}_V(E) \longrightarrow V$ is surjective and the kernel of $\sigma_1$ is $\End{E}$. Thus, we get a 
short exact sequence 
\begin{equation}
\label{eq:V-At-seq}
0 \to \End{E} \xrightarrow{\iota} \mathcal{A}_V(E) \xrightarrow{\sigma_1} V \to 0
\end{equation}
called the $V$--Atiyah exact sequence and it fits into the following 
commutative diagram 
\begin{equation}
\label{functor}
\begin{array}{ccccccccc}
0 & \longrightarrow & \operatorname{End}(E)
& \xrightarrow{\;\iota\;} & \mathcal{A}_V(E)
& \xrightarrow{\;\sigma_1\;} & V
& \longrightarrow & 0
\\[6pt]
&& \big\| && \;\;\downarrow pr_{1} && \;\;\downarrow \phi &&
\\[6pt]
0 & \longrightarrow &  \operatorname{End}(E)
& \xrightarrow{\;\iota\;} & \mathrm{At}(E)
& \xrightarrow{\;\sigma\;} & TX
& \longrightarrow &  0. 
\end{array}
\end{equation}
where $pr_{1}$ is the first projection map.

Let 
\begin{equation}
\label{eq:at-class}
\at[V]{E} \in \coh{1}{X}{V^* \otimes\End{E}}
\end{equation}
denote the extension class of the short exact sequence \eqref{eq:V-At-seq}, called the $V$--Atiyah class.

Thus, we obtain the following characterization. Its proof follows from the standard equivalence of the above descriptions.

\begin{proposition}
\label{equi}
    Let $(V,\phi)$ be a Lie algebroid on $X$. Let $E$ be a vector bundle on $X$. Then the following statements are equivalent: 
   \begin{enumerate}
       \item $E$ admits a $(V, \phi)$--connection.
       \item The $V$--Atiyah sequence in \eqref{eq:V-At-seq} splits.
   \item The $V$--Atiyah class  $\at[V]{E}$ in \eqref{eq:at-class} vanishes.
  
\item \label{d1}
The first order $V$--jet bundle exact sequence 
in \eqref{eq:2} splits.
    \end{enumerate} 
\end{proposition}

The extension class of the first order $V$--jet bundle exact sequence \eqref{eq:2} also lies in $\mathrm{Ext}^1(E,\,E\otimes V^*)=\coh{1}{X}{V^*\otimes\End{E}}$; it agrees with $\at[V]{E}$ up to sign and, by Proposition~\ref{equi}, vanishes if and only if $\at[V]{E}$ does. Hence we also denote it by $\at[V]{E}$.

We now record some elementary observations in the following remark.
\begin{remark} \label{rem:1}
\mbox{}
\begin{enumerate}
     \item \label{U-L} Every usual connection $\nabla$ on $E$ induces a $(V,\phi)$--connection on $E$; more precisely, the induced $(V,\phi)$--connection
is the composition
\[
E \xrightarrow{\ \nabla\ } E\otimes \Omega^1_X \xrightarrow{\ {\rm Id}_{E}\otimes \phi^*\ } E \otimes V^*,
\]
where $\phi^*$ is the homomorphism in \eqref{dual}.

\item \label{lem:sum} Let $E = \bigoplus_{i=1}^{n}E_i$
be the  Krull--Remak--Schmidt decomposition of $E$ (see \cite{At56}).
Then $E$ admits a $(V,\phi)$--connection if and only if each $E_i$ admits a
$(V,\phi)$--connection.

\item \label{prop: phi= 0} If $\phi=0$, then any vector bundle $E$ on $X$ admits a
$(V,\phi)$--connection. Indeed, the
$(V,\phi)$--connections on $E$ are precisely the sections of
$\End{E}\otimes V^*$; in particular, the zero section is a
$(V,\phi)$--connection on $E$.
\end{enumerate}

\end{remark}

Thus only the case $\phi\neq0$ is of interest.

\begin{proposition}\label{oneway}
Let $k$ be perfect. If every indecomposable component of $E$ has degree zero,
then $E$ admits a $(V,\phi)$--connection.
\end{proposition}
\begin{proof}
        If the degree of each indecomposable component of $E$ is zero, $E$ admits a usual connection (see \cite[p.\,86, Theorem 2.3]{Bi05}, \cite[Theorem 4.1]{BS06}). Then from Remark \ref{rem:1} \eqref{U-L}, $E$ admits a  $(V, \phi)$--connection.
    \end{proof}

\begin{remark}\label{rem:oneway}
The converse of Proposition~\ref{oneway} fails: if $\phi=0$, then by
Remark \ref{rem:1} \eqref{prop: phi= 0} every vector bundle $E$, even one with
$\deg(E)\neq0$, admits a $(V,\phi)$--connection, for instance the zero section of
$\End{E}\otimes V^*$.
\end{remark}

\section{Split and nonsplit Lie algebroids and connections}
\label{split-V-connection}

Recall the following definition of split and nonsplit Lie algebroids. 
\begin{definition}\label{def1}
A Lie algebroid $(V,\, \phi)$ on $X$ will be called \textbf{split} if there is
an ${\mathcal O}_X$--linear homomorphism
\begin{equation}
\label{eq:split}
\gamma\, :\, TX \, \longrightarrow\, V
\end{equation}
such that $\phi\circ\gamma\,=\, {\rm Id}_{TX}$. A Lie algebroid $(V,\, \phi)$ on $X$ will
be called \textbf{nonsplit} if it is not split.
\end{definition}

Note that the splitting $\gamma$ in \eqref{eq:split} is only required to be a homomorphism of vector bundles, not of Lie algebroids.

\subsection{Split Lie algebroids and connections over perfect fields}
    
    \begin{proposition}
    \label{prop:split}
    Let $k$ be a perfect field, and let $X$ be a geometrically connected smooth projective curve over $k$. 
    Let $(V, \phi)$ be a split Lie algebroid over $X$, and let $E$ be a vector bundle over $X$.
\begin{enumerate}
\item Suppose $\mathrm{char}(k) = 0$. Then $E$ admits a  $(V, \phi)$--connection if and only if  the degree of each indecomposable component of $E$ is zero. 
\item Suppose $\mathrm{char}(k) = p > 0,$ and the rank of each indecomposable component of $E$ is not divisible by $p$. Then $E$ admits a  $(V, \phi)$--connection if and only if the degree of  each indecomposable component of $E$ is a multiple of $p$.
\end{enumerate}      
\end{proposition}

\begin{proof}
Since the Lie algebroid $(V,\phi)$ is split, there exists an $\mathcal{O}_X$--linear
map $\gamma\colon TX\to V$ such that $\phi\circ\gamma={\rm Id}_{TX}$. If $\nabla$ is a
$(V,\phi)$--connection on $E$, then the composition
$$
E\xrightarrow{\nabla}E\otimes V^*\xrightarrow{{\rm Id}_{E}\otimes\gamma^*}E\otimes\Omega^1_X,
$$
where $\gamma^*$ is the dual of $\gamma$, is a usual connection on $E$, since
$\gamma^*\circ\phi^*={\rm Id}_{\Omega^1_X}$. Together with Remark \ref{rem:1} \eqref{U-L}, this shows
that $E$ admits a $(V,\phi)$-connection if and only if $E$ admits a usual
connection. Now (1) follows from \cite[Theorem~4.1]{BS06}, and (2) follows from
\cite[p.~86, Theorem~2.3]{Bi05}.
\end{proof}

\subsection{Nonsplit Lie algebroids and connections over  perfect fields}
\label{non-split-V-connection}

In this subsection, we consider the nonsplit Lie algebroid $(V,\phi)$ over $X$ with $\phi\neq 0$, since the case $\phi=0$ has already been discussed in Remark \ref{rem:1} \eqref{prop: phi= 0}. 

When $k$ is an algebraically closed field, we obtain the following analogue of \cite[Theorem~4.3]{ABKS25} in arbitrary characteristic (see Theorem~\ref{thm:k-alg-cl}). For this, we recall a useful description of the Atiyah class from \cite{At57}.
Let $E$ be a vector bundle on $X$, and let $\mathrm{at}(E) \in \coh{1}{X}{\End{E} \otimes  \Omega^1_X}$ be the Atiyah class associated to $E$.  By Serre duality, together with the natural
identification $\operatorname{End}(E)^*\cong\operatorname{End}(E)$ induced
by the trace pairing, we have
\begin{equation*}
\begin{aligned}
  \mathrm{at}(E) \in \coh{1}{X}{\End{E} \otimes  \Omega^1_X} & \cong  \coh{0}{X}{\End{E}}^* \\
  & \cong \operatorname{Hom}( \coh{0}{X}{\End{E}},k).
  \end{aligned}
\end{equation*}
Let
\begin{equation}
\label{eq:theta}
\theta :  \coh{0}{X}{\End{E}} \longrightarrow k
\end{equation}
be the  $k$--linear map corresponding to the Atiyah class $\mathrm{at}(E)$ under this identification.

\begin{lemma}[{\normalfont \cite[p.~201--202, Propositions~16 and~18]{At57}}]
\label{lem:nilpotent}
Let $E$ be an indecomposable vector bundle over $X$, and let $\theta$ be the homomorphism in \eqref{eq:theta}.
\begin{enumerate}
\item \label{eq:l1} If $N\in\coh{0}{X}{\End{E}}$ is nilpotent, then $\theta(N)=0$.
\item \label{eq:l2} If $k$ is algebraically closed and $\theta({\rm Id}_E)=0$, then $\theta=0$.
\end{enumerate}
\end{lemma}

Although \cite[p. 202, Proposition 18]{At57} was proved over $\mathbb{C}$, the same proof works for Lemma~\ref{lem:nilpotent} in our setting.

\begin{theorem}
\label{thm:k-alg-cl}
Let $k$ be an algebraically closed field, and let $X$ be a geometrically connected smooth
projective curve over $k$. Let $(V,\phi)$ be a nonsplit Lie algebroid over $X$.
\begin{enumerate}
\item If $\mathrm{char}(k)=0$, then every vector bundle $E$ over $X$ admits a $(V,\phi)$--connection.
\item If $\mathrm{char}(k)=p>0$, and $E$ is a vector bundle over $X$ such that the rank of each indecomposable component of $E$ is not divisible by $p$, then $E$ admits a $(V,\phi)$--connection.
\end{enumerate}
\end{theorem}

\begin{proof} By Remark \ref{rem:1} \eqref{lem:sum}, we may assume that $E$ is indecomposable, of rank $r$
with $r\neq0$ in $k$; this is automatic if $\mathrm{char}(k)=0$, and it is the
hypothesis $p\nmid r$ if $\mathrm{char}(k)=p>0$.
In view of Proposition~\ref{equi}, it suffices to prove that the $V$--Atiyah class
$$
\at[V]{E} \in \coh{1}{X}{V^* \otimes\End{E}}
$$
defined in \eqref{eq:at-class} vanishes. We prove the theorem by contradiction. Suppose that
$$
\at[V]{E} \neq 0.
$$
Using Serre duality and the fact that $\End{E}^* = \End{E}$, we have
\begin{equation*}
\begin{aligned}
 \at[V]{E} \in \coh{1}{X}{V^* \otimes\End{E}}  & \cong \coh{0}{X}{\End{E} \otimes V \otimes \Omega^1_X}^*   \\
  & \cong \operatorname{Hom}( \coh{0}{X}{\End{E} \otimes V \otimes \Omega^1_X}, k).
  \end{aligned}
\end{equation*}
Let
\begin{equation}
\label{eq:theta-V}
\theta_V : \coh{0}{X}{\End{E} \otimes V \otimes \Omega^1_X} \longrightarrow k
\end{equation}
be the $k$--linear map corresponding to the $V$--Atiyah class $\at[V]{E}$. Now, consider the $\mathcal{O}_X$--linear homomorphism
\begin{equation*}
    \eta := {\rm Id}_{\End{E}} \otimes \phi^* : \operatorname{End}(E)\otimes \Omega^1_X \longrightarrow \operatorname{End}(E)\otimes V^*
\end{equation*}
where $\phi^* : \Omega^1_X \longrightarrow V^*$ is the dual of the anchor map. Now, $\eta$ induces the following homomorphism of $k$-vector  spaces
\begin{equation*}
      \eta_* : \coh{1}{X}{\End{E} \otimes  \Omega^1_X} \longrightarrow \coh{1}{X}{\End{E} \otimes  V^*}.
\end{equation*}
By the commutativity of diagram \eqref{functor}, we have
\begin{equation}
\label{eq:at-h}
\eta_* (\mathrm{at}(E)) \,=\, \at[V]{E}.
\end{equation}
 Consider the $\mathcal{O}_X$--linear homomorphism
\begin{equation}
\label{eq:6.01}
\phi \otimes {\rm Id}_{\Omega^1_X} : V \otimes \Omega^1_X \longrightarrow TX \otimes \Omega^1_X = \struct{X},
\end{equation}
where $\phi$ is the anchor map. Tensoring above morphism $\phi \otimes {\rm Id}_{\Omega^1_X}$ in \eqref{eq:6.01} with ${\rm Id}_{\End{E}}$, we get the following morphism
$$\eta' := {\rm Id}_{\End{E}} \otimes (\phi \otimes {\rm Id}_{\Omega^1_X}) : \End{E} \otimes V \otimes \Omega^1_X \longrightarrow \End{E}.$$
Let
\begin{equation}
\label{eq:6.02}
\eta'_* : \coh{0}{X}{\End{E} \otimes V \otimes \Omega^1_X} \longrightarrow \coh{0}{X}{\End{E}}
\end{equation}
be the $k$--linear homomorphism induced from $\eta'$.

Then, in view of \eqref{eq:at-h}, we have the following commutative diagram
\begin{equation}
\label{diag-1}
\begin{tikzcd}
\mathrm{H}^{0}(X, \operatorname{End}(E) \otimes V \otimes \Omega^1_X)
  \arrow[r, "\theta_V"]
  \arrow[d, "\eta'_{*}"']
& k
  \arrow[d, equal]
\\
\mathrm{H}^{0}(X, \operatorname{End}(E))
  \arrow[r, "\theta"]
& k
\end{tikzcd}
\end{equation}
where the $k$--linear maps $\theta_V$, $\theta$ and $\eta'_*$ are constructed  in \eqref{eq:theta-V}, \eqref{eq:theta} and  \eqref{eq:6.02} respectively.

Since $\at[V]{E}\neq 0$ and the Serre duality pairing is perfect, there exists
$
s \in \coh{0}{X}{\End{E}\otimes V\otimes\Omega_X^1}
$
such that
$$
\theta_V(s)\neq 0,
$$
where $\theta_V$ is in \eqref{eq:theta-V}. The commutativity of the diagram in \eqref{diag-1} then implies that
\begin{equation}
\label{eq:6.03}
\theta\circ\eta'_*(s)\neq 0,
\end{equation}
where $\theta$ is constructed in \eqref{eq:theta}.

Consider the section $\eta'_*(s)\in H^0(X,\operatorname{End}(E)).$
Since $E$ is indecomposable and $k$  is algebraically closed field, we can write 
\[
\eta'_*(s)=a\,\operatorname{Id}_E+N,
\]
for some \(a\in k\) and some nilpotent endomorphism \(N\) of \(E\) (see \cite{At57}). By Lemma~\ref{lem:nilpotent}\eqref{eq:l1}, $\theta(N)=0$, so $\theta(\eta'_*(s))=a\,\theta({\rm Id}_E)$, and \eqref{eq:6.03} implies that $a\neq 0$. Since $\mathrm{tr}(N)=0$, the trace of $\eta'_*  (s)$ is
\begin{equation}
\label{eq:6.04}
\mathrm{tr}({\eta'_*  (s)})=a\, r.
\end{equation}

Next, let $\tau : TX \to V$ be any homomorphism. Consider the composition
$$
TX \xrightarrow{\;\tau\;} V \xrightarrow{\;\phi\;} TX.
$$
Since $X$ is a geometrically connected smooth projective curve, every endomorphism of $TX$ is given by multiplication by a scalar. Hence there exists a unique constant $c \in k$ such that
\begin{equation}
\label{eq:6.05}
\phi \circ \tau = c \cdot {\rm Id}_{TX}.
\end{equation}
This defines a $k$--linear homomorphism
\begin{equation}
\label{eq:6.06}
\Phi : \mathrm{H}^{0}\bigl(X, V \otimes \Omega^1_{X}\bigr) \longrightarrow k,
\end{equation}
given by
$$
\Phi(\tau)=c,
$$
where $c$ is in the equation \eqref{eq:6.05}.  Recall that the trace homomorphism
$$
\mathrm{tr} : \End{E}\longrightarrow \mathcal{O}_X
$$
induces, after tensoring with ${\rm Id}_{V\otimes\Omega_X^1}$, a homomorphism
$$
\mathrm{tr}\otimes{\rm Id}_{V\otimes\Omega_X^1}:
\End{E}\otimes V\otimes\Omega_X^1
\longrightarrow
V\otimes\Omega_X^1.
$$
For
$
s\in \coh{0}{X}{\End{E}\otimes V\otimes\Omega_X^1},
$
we denote its image under this homomorphism by
\begin{equation}
\label{eq:bars}
    \bar{s}:=\mathrm{tr}\otimes{\rm Id}_{V\otimes\Omega_X^1}(s)\in \coh{0}{X}{V\otimes\Omega_X^1}.
\end{equation}

Since $\mathrm{tr}\otimes{\rm Id}_{V\otimes\Omega^1_X}$ commutes with ${\rm Id}_{\End{E}}\otimes(\phi\otimes{\rm Id}_{\Omega^1_X})$, the definition of $\eta'_*$ in \eqref{eq:6.02} gives $\phi\circ\bar{s}=\mathrm{tr}(\eta'_*(s))\cdot{\rm Id}_{TX}$. Hence, by the definition of the map $\Phi$ in \eqref{eq:6.06} and \eqref{eq:6.04}, we have
\begin{equation}
 \label{eq:key-scalar}
 \Phi(\bar{s})=\mathrm{tr}({\eta'_*(s)})=
a\,r.
\end{equation}

Since $a\neq0$ and $r\neq 0$ in $k$, $\Phi(\bar{s})=ar\neq0.$ The morphism
\[
\Phi(\bar{s})^{-1}\,\bar{s}
:
TX\longrightarrow V
\]
is well defined, and
\[
\phi\circ
\bigl(
\Phi(\bar{s})^{-1}\,\bar{s}
\bigr)
=
{\rm Id}_{TX}.
\]
Thus $\phi$ admits a splitting, contradicting the assumption that
$(V,\phi)$ is nonsplit. Hence $\at[V]{E}=0.$
Therefore $E$ admits a $(V,\phi)$--connection. This completes the proof.
\end{proof}

From now on, let $k$ be a perfect field of arbitrary characteristic, and let $X$ be a geometrically connected smooth projective curve over $k$. Since the existence criterion for split Lie algebroids has already been established (see Proposition~\ref{prop:split}), we restrict our attention to the case of nonsplit Lie algebroids.

Let $\bar{k}$ be an algebraic closure of $k$. Consider the fiber product
\begin{equation}
\label{eq:fp-curve}
Y := X \times_k \bar k
\end{equation}
and the natural projection
\begin{equation}
\label{eq:f}
  f : Y \longrightarrow X  
\end{equation}
 induced by the inclusion $k \hookrightarrow \bar k$. It is easy to see that the morphism $f : Y \to X$ in \eqref{eq:f} is faithfully flat.  Since $X$ is a smooth curve, the sheaf \(\Omega^1_{X/k}\) is locally free of rank one and 
  there is a canonical isomorphism (see \cite[Proposition~1.24(a), p. 217]{Liu})
$$
\Omega^1_{Y/{\bar{k}}}
\cong
f^*\Omega^1_{X/k}.
$$

 Now using the fact that $\Omega^1_{Y/k}\cong \Omega^1_{Y/\bar{k}}$ for perfect field $k$  and natural
isomorphism
$$
\mathcal{H}om_{\mathcal O_Y}(f^*\Omega^1_{X/k},\mathcal O_Y)
\cong
f^*\mathcal{H}om_{\mathcal O_X}(\Omega^1_{X/k},\mathcal O_X),
$$
we deduce that the differential morphism 
\begin{equation}
\label{eq:diff-1}
df : TY  \longrightarrow f^*TX.
\end{equation}
 is an isomorphism.   Next, given a Lie algebroid $(V,\phi)$ over $X$, consider the following commutative diagram
\begin{equation}
\label{pullback}
\begin{tikzcd}
W \arrow[r,"p"] \arrow[d,"\widehat{\phi}"']
&
f^*V \arrow[d,"f^*\phi"]
\\
TY \arrow[r,"df"]
&
f^*TX
\end{tikzcd}
\end{equation}
where $$W := TY \times_{f^*TX} f^*V$$
is the fiber product, $\widehat{\phi}:W\to TY$ and $p:W\to f^*V$ are the natural projections from the fiber product. 
Equivalently, $W$ is the subbundle of $TY\oplus f^*V$ whose fiber over a point $y\in Y$ is
$$
W_y=\{(a,b)\in T_yY\oplus(f^*V)_y \mid df(a)=f^*\phi(b)\}.
$$
The Lie algebra structure on $V$ induces a Lie algebra structure on $f^*V$. Together with the Lie bracket on $TY$, this endows $W$ with a natural Lie algebra structure for which the projection maps $p$ and $\widehat{\phi}$ are Lie algebra homomorphisms. Consequently, $(W,\widehat{\phi})$ is a Lie algebroid over $Y$.

Since the differential
$
df : TY\longrightarrow f^*TX
$
in \eqref{eq:diff-1} is an isomorphism, the fiber product $W$ in \eqref{pullback} is canonically identified with $f^*V$, that is,
\begin{equation}
\label{eq:id-1}
W = TY\times_{f^*TX}f^*V\cong f^*V.
\end{equation}
Under this identification, the anchor map
\begin{equation}
\label{eq:anchor-1}
\widehat{\phi} = (df)^{-1}\circ f^*\phi
\end{equation}
is identified with the pullback of anchor map
\begin{equation}
\label{eq:id-2}
f^*\phi:f^*V\longrightarrow f^*TX\cong TY.
\end{equation}
Henceforth, we make the canonical identification
\begin{equation}
\label{eq:set-1}
(W,\widehat{\phi}) = (f^*V,f^*\phi).
\end{equation}

\begin{lemma}
\label{iifsplit}
Let $f:Y \longrightarrow X $ be the morphism defined in \eqref{eq:f}, and let $(V,\phi)$ be a Lie algebroid over $X$ with pullback  $(W,\widehat{\phi})$ in \eqref{eq:set-1}.  Then $(V,\phi)$ is nonsplit if and only if $(W,\widehat\phi)$ is nonsplit.
\end{lemma}

\begin{proof}
Suppose that $(V, \phi)$ is a split Lie algebroid, that is, there exists an $\struct{X}$--linear morphism 
 $\gamma : TX \to V$ such that 
$\phi\circ\gamma = {\rm Id}_{TX}$. Since $f^*$ is a covariant functor on the category of quasicoherent
sheaves, we have
$$
f^*\phi\circ f^*\gamma \;=\; f^*(\phi\circ\gamma)\;=\;f^*({\rm Id}_{TX})
\;=\;{\rm Id}_{f^*TX}.
$$
Under the identifications $W \cong f^*V$, $TY \cong f^*TX$, and
$\widehat\phi = f^*\phi$, the morphism $\widehat\gamma : =f^*\gamma \colon
TY \to W$ satisfies $\widehat\phi\circ\widehat\gamma = {\rm Id}_{TY}$. Thus,
$(W,\widehat\phi)$ is split.

Conversely, assume that the Lie algebroid $(W,\widehat{\phi}) = (f^*V,f^*\phi)$ is split. In view of the functorial property of $f^*$, we have
$$
f^*\mathcal{H}om_{\mathcal O_X}(TX,V) \;\cong\; \mathcal{H}om_{\mathcal O_Y}(f^*TX,f^*V)
\;\cong\;\mathcal{H}om_{\mathcal O_Y}(TY,W).
$$

Let $\mathcal{F}$ be a locally free $\struct{X}$-module. Then, by \cite[Corollary 2.27, p.~187]{Liu}, for every $i \geq 0$, there is a canonical isomorphism
\begin{equation}
\label{eq:iso-6.1}
\coh{i}{X}{\mathcal{F}} \otimes_k \bar{k}
\xrightarrow{\ \sim\ }
\coh{i}{Y}{f^*\mathcal{F}}.
\end{equation}

Applying the canonical isomorphism \eqref{eq:iso-6.1} with $i=0$ and $\mathcal{F}=\HOM[\struct{X}]{TX}{V},$
and using the identification $\coh{0}{X}{\HOM[\struct{X}]{TX}{V}} = \Hom[\struct{X}]{TX}{V},$
we obtain a canonical $\bar{k}$--linear isomorphism
\begin{equation}
\label{Bigpsi}
\Psi\colon
\Hom[\struct{X}]{TX}{V}\otimes_k\bar{k}
\xrightarrow{\ \sim\ }
\Hom[\struct{Y}]{TY}{W},
\end{equation}
given by
\begin{equation}
\label{eq:iso-6.2}
\Psi(\gamma\otimes 1) =   f^*\gamma.
\end{equation}
In particular, if we take  $V=TX$, $\Psi$ in \eqref{Bigpsi} gives an isomorphism
\begin{equation}
\label{eq:Psi'-6.4}
\Psi' \colon
\Hom[\struct{X}]{TX}{TX}\otimes_k\bar{k}
\xrightarrow{\ \sim\ }
\Hom[\struct{Y}]{TY}{TY},
\end{equation}
where
$\Psi'({\rm Id}_{TX}\otimes1) = {\rm Id}_{TY}$. 
Define a $k$--linear map
\begin{equation}
\label{eq:phi-6.4}
\Lambda : \Hom[\struct{X}]{TX}{V} \longrightarrow \Hom[\struct{X}]{TX}{TX}
\end{equation}
by  $\Lambda (\gamma ) = \phi \circ \gamma$. Next, define a $\bar{k}$--linear map
\begin{equation}
\label{eq:phi'-6.4}
\Lambda' :  \Hom[\struct{Y}]{TY}{W} \longrightarrow  \Hom[\struct{Y}]{TY}{TY}
\end{equation}
by $\Lambda' (\sigma) = \widehat{\phi} \circ \sigma$. Then we have the following commutative diagram
\begin{equation}
\label{eq:diag}
\xymatrix{
\Hom[\struct{X}]{TX}{V}\otimes_k\bar{k}
\ar[r]^-{\Lambda\otimes {\rm Id}_{\bar{k}}}
\ar[d]_{\Psi}^{\wr}
&
\Hom[\struct{X}]{TX}{TX}\otimes_k\bar{k}
\ar[d]^{\wr}_{\Psi'}
\\
\Hom[\struct{Y}]{TY}{W}
\ar[r]^-{\Lambda'}
&
\Hom[\struct{Y}]{TY}{TY}
}
\end{equation}
where $\Psi$, $\Psi'$, $\Lambda$ and $\Lambda'$ are defined in \eqref{Bigpsi}, \eqref{eq:Psi'-6.4}, \eqref{eq:phi-6.4} and \eqref{eq:phi'-6.4} respectively. Since $(W,\widehat\phi)$ is split, there exists an $\struct{Y}$--linear morphism $\delta:TY\to W$ such that $\Lambda'(\delta)=\widehat\phi\circ \delta={\rm Id}_{TY}$. By the commutativity of \eqref{eq:diag},
$$
{\rm Id}_{TX}\otimes 1=\Psi'^{-1}({\rm Id}_{TY})=(\Lambda\otimes {\rm Id}_{\bar k})\bigl(\Psi^{-1}(\delta)\bigr)\in\Img{\Lambda}\otimes_k\bar k .
$$
Since $X$ is geometrically connected, $\Hom[\struct{X}]{TX}{TX}=\coh{0}{X}{\struct{X}}=k\cdot{\rm Id}_{TX}$, so the $k$-subspace $\Img{\Lambda}$ is either $0$ or $k\cdot {\rm Id}_{TX}$. It is nonzero, because $\Img{\Lambda}\otimes_k\bar k$ contains ${\rm Id}_{TX}\otimes 1\neq 0$. Hence there exists an $\struct{X}$--linear morphism $\gamma_0:TX\to V$ such that $\phi\circ\gamma_0={\rm Id}_{TX}$, that is, $(V,\phi)$ is split. This completes the proof.
\end{proof}

\begin{lemma}
\label{iifconn}
Let $f:Y \longrightarrow X $ be the morphism defined in \eqref{eq:f}, and let $(V,\phi)$ be a Lie algebroid over $X$ with pullback  $(W,\widehat{\phi})$ in \eqref{eq:set-1}.  Let $E$ be a vector bundle on $X$. If the pullback  bundle $f^{*}E$ over $Y$ admits a $(W,\widehat{\phi})$--connection, then the vector bundle $E$ over $X$ admits a $(V,\phi)$--connection.
\end{lemma}
\begin{proof}
Consider the $(V,\phi)$--jet bundle exact sequence  (see \eqref{eq:2})
\begin{equation}
\label{eq:jet-6.4}
0\longrightarrow E\otimes V^* \xrightarrow{\iota_E} J^1_{V}(E)\xrightarrow{p_E} E\longrightarrow 0,
\end{equation}
associated with the vector bundle $E$ over $X$. Let
\begin{equation}
\label{eq:coh-6.5}
\at[V]{E} \in \coh{1}{X}{V^* \otimes\End{E}}
\end{equation}
be the corresponding extension class. Applying base change to $\bar{k}$ to the $(V,\phi)$--jet bundle exact sequence \eqref{eq:jet-6.4}, we obtain the following short exact sequence
\begin{equation}
\label{eq:base-change-6.6}
0 \longrightarrow (E\otimes V^*)\otimes_k \bar{k}
\xrightarrow{\iota_E \otimes {\rm Id}_{\bar{k}}} J^1_{V}(E)\otimes_k \bar{k}
\xrightarrow{p_E \otimes {\rm Id}_{\bar{k}}} E\otimes_k \bar{k}
\longrightarrow 0
\end{equation}
of vector bundles over $Y = X\times_k\bar{k}$.
The short exact sequence \eqref{eq:base-change-6.6} is  precisely the pullback of \eqref{eq:jet-6.4} given as follows
\begin{equation}
\label{eq:pullback-jet}
0 \longrightarrow f^*(E\otimes V^*)
\xrightarrow{f^*\iota_E} f^*{J^1_{V}}(E)
\xrightarrow{f^*p_E}f^*E
\longrightarrow 0.
\end{equation}
By definition of the first order jet bundle, $f^*J^1_V(E)\cong J^1_W(f^*E)$. Hence \eqref{eq:pullback-jet} is the $(W,\widehat{\phi})$--jet bundle exact sequence of $f^*E$, and its extension class is
\begin{equation}
\label{eq:ext-class-W}
\at[W]{f^*E} \in \coh{1}{Y}{f^*V^* \otimes\End{f^*E}}.
\end{equation}
By flat base change (see \cite[Corollary 2.27, p.~187]{Liu}), there is an isomorphism of $\bar{k}$-vector spaces
\begin{align*}
\coh{1}{Y}{f^*V^* \otimes \End{f^*E}}
&\cong \coh{1}{Y}{(V^*\otimes_k\bar{k}) \otimes \End{E\otimes_k\bar{k}}}\\
&\cong \coh{1}{X}{V^* \otimes \End{E}} \otimes_k \bar{k}.
\end{align*}
Since extension classes are compatible with flat base change, we have
\begin{equation}
\label{eq:at-cl-comparison}
\at[W]{f^*E} = \at[V]{E} \otimes 1.
\end{equation}

Now suppose that the pullback vector bundle $f^*E$ admits a $(W,\widehat{\phi})$--connection. Then the $(W,\widehat{\phi})$--Atiyah class vanishes, i.e., $\at[W]{f^*E}=0$. By the equality of extension classes in \eqref{eq:at-cl-comparison}, it follows that $\at[V]{E}\otimes 1=0$, which in turn implies that $\at[V]{E}=0$. Hence, the $(V,\phi)$--jet bundle exact sequence in \eqref{eq:jet-6.4} splits, and therefore $E$ admits a $(V,\phi)$--connection. This completes the proof.
\end{proof}

\begin{theorem}
\label{lem:components}
Let $k$ be a perfect field, and let $X$ be a geometrically connected smooth projective curve over $k$. Let $f : Y \longrightarrow X$ be the morphism defined in \eqref{eq:f}, and let $E$ be an indecomposable vector bundle over $X$. Let
\begin{equation}
\label{eq:KRS-fE}
f^*E \,\cong\, F_1 \oplus \cdots \oplus F_e
\end{equation}
be the Krull--Remak--Schmidt decomposition of the pullback bundle $f^*E$ over $Y$. Then all $F_j$ have the same rank $\ell$ and the same degree $d$, and
\begin{equation}
\label{eq:rank-deg}
\operatorname{rank}(E) \,=\, e\,\ell, \qquad \deg(E) \,=\, e\,d .
\end{equation}
In particular, if $\mathrm{char}(k) = p > 0$ and $p \nmid \operatorname{rank}(E)$, then $p \nmid \operatorname{rank}(F_j)$ for all $j = 1, \ldots, e$.
\end{theorem}

\begin{proof}
By \cite[\S4]{At56}, the decomposition \eqref{eq:KRS-fE} corresponds to orthogonal idempotents
$\varepsilon_1,\ldots,\varepsilon_e\in\coh{0}{Y}{\End{f^*E}}$
with $\sum_{l=1}^{e}\varepsilon_l={\rm Id}_{f^*E}$ and $\Img{\varepsilon_l}=F_l$.

In view of the canonical isomorphism \eqref{eq:iso-6.1} with $i=0$, we have
\begin{equation}
\label{eq:End-bc}
\coh{0}{Y}{\End{f^*E}} \,\cong\, \coh{0}{X}{\End{E}} \otimes_k \bar{k}, 
\end{equation}
so each $\varepsilon_l$ is a finite sum of elements of the form $A \otimes c$, where $A \in \coh{0}{X}{\End{E}}$ and $c \in \bar{k}$.
Hence there exists a finite extension $K'$ of $k$ inside $\bar{k}$ such that
\begin{equation}
\label{eq:idem-K'}
\varepsilon_j \,\in\, \coh{0}{X}{\End{E}} \otimes_k K' \qquad \text{for all } j = 1, \ldots, e .
\end{equation}
Since $k$ is perfect, $K'/k$ is finite separable extension, so there exists a finite Galois extension $K/k$ such that $k\subset K'\subset K$. In
particular, 
\begin{equation}
\label{eq:idem-K}
\varepsilon_j \,\in\, \coh{0}{X}{\End{E}} \otimes_k K \qquad \text{for all } j = 1, \ldots, e .
\end{equation}
Let
$n:=[K:k]$.
 Consider the fiber product
\begin{equation}
\label{eq:XK}
X_K \,:=\, X \times_k K
\end{equation}
and the natural projections $\pi : X_K \longrightarrow X$ and $q : Y \longrightarrow X_K$. 
By flat base change \cite[Corollary~2.27, p.~187]{Liu}, applied to $\pi$ and
to $q$, we have
\begin{align}
\coh{0}{X_K}{\End{\pi^*E}} &\cong \coh{0}{X}{\End{E}}\otimes_k K,
\label{eq:End-cc}\\
\coh{0}{Y}{\End{f^*E}} &\cong \coh{0}{X_K}{\End{\pi^*E}}\otimes_K \bar{k}.
\label{eq:End-dc}
\end{align}
Under the isomorphisms \eqref{eq:End-bc}, \eqref{eq:End-cc} and
\eqref{eq:End-dc}, which are compatible since $f=\pi\circ q$, the natural
homomorphism
\[
\rho\colon \coh{0}{X_K}{\End{\pi^*E}} \longrightarrow \coh{0}{Y}{\End{f^*E}},
\]
$$\psi\longmapsto q^*\psi,$$
becomes the map
\[
\coh{0}{X}{\End{E}}\otimes_k K \longrightarrow \coh{0}{X}{\End{E}}\otimes_k \bar{k}
\]
$$ \psi \longmapsto \psi\otimes 1,$$
induced by the inclusion $K\subset\bar{k}$. This map is injective, since $k$ is
a field, and its image is the subspace $\coh{0}{X}{\End{E}}\otimes_k K$. Hence by \eqref{eq:idem-K}, for each $j$ there is a unique element $\varepsilon'_j\in\coh{0}{X_K}{\End{\pi^*E}}$ such that $\rho(\varepsilon'_j)=\varepsilon_j$.
 Since $\rho$ is an injective homomorphism of $k$-algebras, $\varepsilon'_1,\ldots,\varepsilon'_e$ are orthogonal idempotents in $\coh{0}{X_K}{\End{\pi^*E}}$ satisfying $\sum_{l=1}^{e}\varepsilon'_l={\rm Id}_{\pi*E}$.
Therefore we obtain a decomposition
\begin{equation}
\label{eq:KRS-piE}
\pi^*E \,=\, G_1 \oplus \cdots \oplus G_e, \qquad G_j := \Img{\varepsilon'_j}, \qquad q^*G_j \,\cong\, F_j .
\end{equation}
Each $G_j$ is a direct summand of $\pi^*E$, and hence a vector bundle over $X_K$. Moreover, each $G_j$ is indecomposable. Indeed, if $G_j = G' \oplus G''$ with $G' \neq 0$ and $G'' \neq 0$, then $F_j \cong q^*G' \oplus q^*G''$ with both summands nonzero, which contradicts the fact that $F_j$ is indecomposable.

Let $g\in \mathrm{Gal}(K/k)$. Consider the automorphism
\begin{equation}
\label{eq:gX}
g_X \,:=\, {\rm id}_X\times\operatorname{Spec}(g)\colon X_K\longrightarrow X_K
\end{equation}
of the scheme $X_K$, whose inverse is $(g^{-1})_X$; note that
$\pi\circ g_X=\pi$. For a vector bundle $G$ over $X_K$, we call its pullback
$g_X^*G$ the Galois conjugate of $G$ by $g$. Since pullbacks along $g_X$ and
$(g^{-1})_X$ are mutually inverse up to isomorphism and commute with direct
sums, $g_X^*G$ is indecomposable if and only if $G$ is. Clearly
$\operatorname{rank}(g_X^*G)=\operatorname{rank}(G)$. Moreover, pullback along
$g_X$ induces $g$-semilinear bijections
\begin{equation}
\label{eq:gX-coh}
\coh{i}{X_K}{G}\longrightarrow\coh{i}{X_K}{g_X^*G},
\end{equation}
 for $i=0,1$. So $\chi(g_X^*G)=\chi(G)$, and hence $\deg(g_X^*G)=\deg(G)$ by the
Riemann--Roch theorem.

Since $K/k$ is Galois, we have an isomorphism of $K$-algebras
$$
K \otimes_k K \,\xrightarrow{\ \sim\ }\, \prod_{g \in \mathrm{Gal}(K/k)} K,
$$
given by 
$$ a \otimes b \,\longmapsto\, \bigl(a\, g(b)\bigr)_{g \in \mathrm{Gal}(K/k)}.$$
Consequently, $X_K \times_X X_K \cong \coprod_{g \in \mathrm{Gal}(K/k)} X_K$, where on the component indexed by $g$ the first projection is ${\rm Id}_{X_K}$ and the second projection is $g_X$. Since $\pi$ is affine and flat, base change gives
\begin{equation}
\label{eq:Galois-twists}
\pi^*\pi_*G \,\cong\, \bigoplus_{g \in \mathrm{Gal}(K/k)} g_X^*G.
\end{equation}
 Furthermore, since $\pi_*\struct{X_K} = \struct{X} \otimes_k K$, the projection formula gives
\begin{equation}
\label{eq:pi-push-pull}
\pi_*\pi^*E \,\cong\, E \otimes_{\struct{X}} \pi_*\struct{X_K} \,\cong\, E^{\oplus n} .
\end{equation}

Now, from \eqref{eq:KRS-piE}, $\pi_*G_1$ is a nonzero direct summand of $\pi_*\pi^*E$. Since $E$ is indecomposable, \eqref{eq:pi-push-pull} and the Krull--Remak--Schmidt theorem \cite{At56} imply that $\pi_*G_1 \cong E^{\oplus a}$ for some integer $a \geq 1$. Applying $\pi^*$ and using \eqref{eq:Galois-twists} and \eqref{eq:KRS-piE} for $G_1$, we get
$$
\bigoplus_{g \in \mathrm{Gal}(K/k)} g_X^*G_1 \,\cong\, \pi^*\pi_*G_1 \,\cong\, (\pi^*E)^{\oplus a} \,\cong\, \bigoplus_{j=1}^{e} G_j^{\oplus a} .
$$
Since all $g_X^*G_1$ and all $G_j$ are indecomposable, the Krull--Remak--Schmidt theorem on $X_K$ implies that each $G_j$ is isomorphic to $g_X^*G_1$ for some $g \in \mathrm{Gal}(K/k)$. Therefore $\operatorname{rank}(G_j) = \operatorname{rank}(G_1)$ and $\deg(G_j) = \deg(G_1)$ for all $j$. Since rank and degree are invariant under extension of the base field (use \eqref{eq:iso-6.1}, applied to $q\colon Y\to X_K$, and the Riemann--Roch theorem), it follows from \eqref{eq:KRS-piE} that
$$
\operatorname{rank}(F_j) \,=\, \operatorname{rank}(G_1) \,=:\, \ell \qquad \text{and} \qquad \deg(F_j) \,=\, \deg(G_1) \,=:\, d
$$
for all $j = 1, \ldots, e$. Consequently, $\operatorname{rank}(E) = \operatorname{rank}(f^*E) = \sum_{j} \operatorname{rank}(F_j) = e\,\ell$ and $\deg(E) = \deg(f^*E) = \sum_{j} \deg(F_j) = e\,d$, which proves \eqref{eq:rank-deg}. Finally, if $p \nmid \operatorname{rank}(E) = e\,\ell$, then $p \nmid \ell$. This completes the proof.
\end{proof}

Theorem~\ref{lem:components} is closely related to the description of indecomposable vector bundles over perfect fields used in \cite{Bi05} and \cite[\S 7]{BR08}.

\begin{theorem}
\label{the:nonsplit}
Let $k$ be a perfect field, and let $X$ be a geometrically connected smooth projective curve over $k$.
Let $(V, \phi)$ be a nonsplit Lie algebroid over $X$.
\begin{enumerate}
\item Suppose $\mathrm{char}(k) = 0$. Then every vector bundle $E$ over $X$ admits a  $(V, \phi)$--connection.
\item Suppose $\mathrm{char}(k) = p > 0$. Let $E$ be a vector bundle over $X$ such that the rank of each indecomposable component of $E$ is not divisible by $p$. Then $E$ admits a  $(V, \phi)$--connection.
\end{enumerate}
\end{theorem}

\begin{proof}
By Remark~\ref{rem:1}\eqref{lem:sum}, we may assume that $E$ is indecomposable.
Let $f : Y \longrightarrow X$ be the morphism in \eqref{eq:f}. Since $X$ is a geometrically connected smooth projective curve over $k$, the curve $Y$ in \eqref{eq:fp-curve} is an irreducible smooth projective curve over $\bar{k}$. Since $(V, \phi)$ is nonsplit, Lemma~\ref{iifsplit} implies that its pullback $(W, \widehat{\phi})$ in \eqref{eq:set-1} is a nonsplit Lie algebroid over $Y$.

(1) Suppose $\mathrm{char}(k) = 0$. Then, by Theorem~\ref{thm:k-alg-cl}(1) applied to $(W,\widehat{\phi})$ on $Y$, the pullback bundle $f^*E$ admits a $(W, \widehat{\phi})$--connection.

(2) Suppose $\mathrm{char}(k) = p > 0$. Since $E$ is indecomposable, the hypothesis says that $p \nmid \operatorname{rank}(E)$. Let
$$
f^*E \,\cong\, F_1 \oplus \cdots \oplus F_e
$$
be the Krull--Remak--Schmidt decomposition of $f^*E$. Then, by Theorem~\ref{lem:components}, $p \nmid \operatorname{rank}(F_j)$ for all $j = 1, \ldots, e$. Thus $f^*E$ satisfies the hypothesis of Theorem~\ref{thm:k-alg-cl}(2) on $Y$, and hence $f^*E$ admits a $(W, \widehat{\phi})$--connection.

In either case, Lemma~\ref{iifconn} implies that $E$ admits a $(V, \phi)$--connection. This completes the proof.
\end{proof}

The following example shows that the converse of Theorem~\ref{thm:k-alg-cl}(2) does not hold. Since every algebraically closed field is perfect, it also shows that the converse of Theorem~\ref{the:nonsplit}(2) does not hold.
   
   \begin{example}
\label{ex:converse} Let $k$ be an algebraically closed field with $\mathrm{char}(k)=p>0$, and let $X$ be a smooth projective curve over $k$ of genus at least $2$. Let $L\longrightarrow X$ be a line bundle of degree $1$, and consider the Atiyah algebroid $(\operatorname{At}(L),\sigma)$ of $L$ (see Example~\ref{exmp:1}\eqref{ex:1d}), which fits in the exact sequence
\[
0\longrightarrow \End{L}=\struct{X}\longrightarrow \operatorname{At}(L)\xrightarrow{\ \sigma\ } TX\longrightarrow 0 .
\]

Since $\deg(L)=1$, the Lie algebroid $(\operatorname{At}(L),\sigma)$ is nonsplit \cite{Bi05}.
Let $E$ be a stable vector bundle of rank $p$ and degree $0$. Then $E$ is indecomposable and $p\mid\mathrm{rank}(E)$. Since $\deg(E)=0$, $E$ admits a usual connection by Proposition~\ref{oneway}, and hence an $(\operatorname{At}(L),\sigma)$--connection by Remark \ref{rem:1} \eqref{U-L}. 
\end{example}

Next, we would like to develop a criterion for the existence of Lie algebroid connection over an arbitrary field. 

\section{A criterion over an arbitrary field}
\label{sec:iff}
In this section we give a criterion for a vector bundle $E$ over a curve $X$ defined over an arbitrary field to admit a $(V,\phi)$--connection (Lemma~\ref{thm:criterion} and Theorem \ref{cor:criterion-general}). The criterion is formulated in terms of an ideal $\mathscr{I}_{E,V}$ of $\coh{0}{X}{\End{E}}$ determined by the anchor map, and not in terms of the rank and the degree of $E$ alone. 

Throughout this section, $k$ is an arbitrary field and $X$ is a geometrically connected smooth projective curve over $k$. Let $E$ be a vector bundle over $X$. The maps $\theta$ in \eqref{eq:theta}, $\theta_V$ in \eqref{eq:theta-V}, $\eta'_*$ in \eqref{eq:6.02} and $\Phi$ in \eqref{eq:6.06}, together with the commutative diagram \eqref{diag-1}, were introduced in Subsection~\ref{non-split-V-connection} for the proof of Theorem~\ref{thm:k-alg-cl}, where $k$ is algebraically closed. Neither their construction nor the commutativity of \eqref{diag-1} uses this assumption, so they are available over an arbitrary field $k$. Under the identification $\coh{0}{X}{V\otimes\Omega^1_X}=\Hom[\struct{X}]{TX}{V}$, the map
$$\Phi\colon\coh{0}{X}{V\otimes\Omega^1_X}\to\coh{0}{X}{\struct{X}}=k$$
is induced by the homomorphism $\phi\otimes{\rm Id}_{\Omega^1_X}$ in \eqref{eq:6.01}, and, by \eqref{eq:6.05}, it is characterized by
\begin{equation}
\label{eq:Phi-def}
\phi\circ\tau\,=\,\Phi(\tau)\cdot{\rm Id}_{TX}\qquad\text{for all }\ \tau\in\coh{0}{X}{V\otimes\Omega^1_X}.
\end{equation}
Moreover, for $A\in\coh{0}{X}{\End{E}}$, $\tau\in\coh{0}{X}{V\otimes\Omega^1_X}$ and $s\in\coh{0}{X}{\End{E}\otimes V\otimes\Omega^1_X}$, we have
\begin{equation}
\label{eq:Phi-relations}
\eta'_*(A\otimes\tau)\,=\,\Phi(\tau)\cdot A\qquad\text{and}\qquad \Phi(\bar{s})\,=\,\mathrm{tr}\bigl(\eta'_*(s)\bigr),
\end{equation}
where $\bar{s}:=\mathrm{tr}\otimes{\rm Id}_{V\otimes\Omega^1_X}(s).$

Define
\begin{equation}
\label{eq:IE}
\mathscr{I}_{E,V}:=\Img{\eta'_*}\subset\coh{0}{X}{\End{E}}.
\end{equation}
The sheaf $\End{E}\otimes V\otimes\Omega^1_X$ is a sheaf of bimodules over $\End{E}$ via
\[
a\cdot(A\otimes v\otimes\omega)\cdot b:=(aAb)\otimes v\otimes\omega
\]
for local sections $a,b,A$ of $\End{E}$, $v$ of $V$ and $\omega$ of $\Omega^1_X$. Taking global sections, $\coh{0}{X}{\End{E}\otimes V\otimes\Omega^1_X}$ becomes a bimodule over the $k$-algebra $\coh{0}{X}{\End{E}}$. Note that $\eta'_*$ is a homomorphism of $\coh{0}{X}{\End{E}}$-bimodules, and its image $\mathscr{I}_{E,V}$ is an ideal of $\coh{0}{X}{\End{E}}$.

\begin{theorem}
\label{thm:IE-split}
    Let $(V,\phi)$ be a Lie algebroid over $X$, and let $E$ be a vector bundle of rank $r$ over $X$.
     \begin{enumerate}
         \item If $(V,\phi)$ is split, then ${\rm Id}_E\in \mathscr{I}_{E,V}$.
         \item If ${\rm Id}_E\in \mathscr{I}_{E,V}$ and $r\neq 0$ in $k$, then $(V,\phi)$ is split.
     \end{enumerate}
\end{theorem}

\begin{proof}
\begin{enumerate}
    \item  Since $(V,\phi)$ is split, there exists $\gamma\colon TX\to V$ as in \eqref{eq:split}. Viewing $\gamma$ as an element of $\coh{0}{X}{V\otimes\Omega^1_X}$, we have $\Phi(\gamma)=1$ by \eqref{eq:Phi-def}. Using \eqref{eq:Phi-relations}, $\eta'_*({\rm Id}_E\otimes\gamma)=\Phi(\gamma)\cdot{\rm Id}_E={\rm Id}_E$. It shows that ${\rm Id}_E\in\mathscr{I}_{E,V}$.

\item  Suppose that ${\rm Id}_E\in\mathscr{I}_{E,V}$ and $r\neq0$ in $k$. By \eqref{eq:IE}, there exists $s\in\coh{0}{X}{\End{E}\otimes V\otimes\Omega^1_X}$ such that $\eta'_*(s)={\rm Id}_E$. Then, by \eqref{eq:Phi-relations},
$$
\Phi(\bar{s})\,=\,\mathrm{tr}\bigl(\eta'_*(s)\bigr)\,=\,\mathrm{tr}({\rm Id}_E)\,=\,r\,\neq\,0 .
$$
Hence $\gamma_0:=r^{-1}\bar{s}\colon TX\to V$ satisfies $\phi\circ\gamma_0=r^{-1}\Phi(\bar{s})\cdot{\rm Id}_{TX}={\rm Id}_{TX}$ by \eqref{eq:Phi-def}, that is, $\gamma_0$ is a splitting of $\phi$. Hence $(V,\phi)$ is split. 
\end{enumerate}
\end{proof}

Corollaries \ref{cor:Id-independent} and \ref{split:cri} are immediate consequences of Theorem~\ref{thm:IE-split}.

\begin{corollary}
\label{cor:Id-independent}
    Let $E$ and $E'$ be two vector bundles over $X$ such that both $\operatorname{rank}(E)\neq 0,$ $\operatorname{rank}(E')\neq 0$ in $k$. Then
    $$
    {\rm Id}_E\in \mathscr{I}_{E,V} \iff {\rm Id}_{E'}\in \mathscr{I}_{E',V}
    $$
    for every Lie algebroid $(V, \phi)$ over $X.$
\end{corollary}

\begin{corollary}
\label{split:cri}
Let $(V,\phi)$ be a Lie algebroid over $X$, and let $E$ be a vector bundle over
$X$ whose rank is nonzero in $k$. Then ${\rm Id}_E\in\mathscr{I}_{E,V}$ if and
only if $(V,\phi)$ is split.
\end{corollary}

\begin{lemma}
\label{lem:nonsurj}
Let $(V,\phi)$ be a Lie algebroid over $X$ whose anchor map $\phi$ is not
surjective. Then ${\rm Id}_E\notin\mathscr{I}_{E,V}$ for every vector bundle $E$ over $X$.
\end{lemma}

\begin{proof}Since $\phi\colon V\to TX$ is not surjective,
its cokernel $Q$ is a nonzero coherent sheaf on $X$. Choose a closed point $x$
in the support of $Q$, so that $Q_x\neq0$. Since $Q$ is coherent, $Q_x$ is a
finitely generated module over the local ring $(\mathcal{O}_{X,x},\mathfrak{m}_x)$,
and Nakayama's lemma gives $\mathfrak{m}_xQ_x\neq Q_x$, that is,
$Q(x)=Q_x/\mathfrak{m}_xQ_x\neq0$. As tensoring with $\kappa(x)$ is right exact,
$Q(x)$ is the cokernel of the fiber map
\[
\phi(x)\colon V(x)\longrightarrow T_xX .
\]
Hence $\phi(x)$ is not surjective, and since $\dim T_xX=1$, we get $\phi(x)=0$.

Now let $s\in\coh{0}{X}{\End{E}\otimes V\otimes\Omega^1_X}$, and write
$s=\sum_i A_i\otimes v_i\otimes\omega_i$ for local sections $A_i$ of $\End{E}$, $v_i$ of $V$ and $\omega_i$ of $\Omega^1_X$ near $x$. Then by definition of $\eta'_*$ \ref{eq:6.02},

\[
\eta'_*(s)=\sum_i \omega_i(\phi(v_i))\,A_i .
\]
But $\omega_i(\phi(v_i))(x)$ =
$\omega_i(x)\bigl(\phi(x)(v_i(x))\bigr)=0$. Therefore
$\eta'_*(s)(x)=0$ in $\End{E}(x)=\operatorname{End}(E(x))$, so every element of
$\mathscr{I}_{E,V}$ vanishes at $x$. On the other hand,
${\rm Id}_E(x)={\rm Id}_{E(x)}\neq0$, since $\dim E(x)=\operatorname{rank}(E)\geq1$. Hence
${\rm Id}_E\notin\mathscr{I}_{E,V}$.
\end{proof}

\begin{remark}
\label{rem:IE-meaning}
Under the identification $\coh{0}{X}{\End{E}\otimes V\otimes\Omega^1_X}=\Hom[\struct{X}]{E\otimes TX}{E\otimes V}$, the map $\eta'_*$ is given by $s\mapsto({\rm Id}_E\otimes\phi)\circ s$. Thus ${\rm Id}_E\in \mathscr{I}_{E,V}$ if and only if the homomorphism ${\rm Id}_E\otimes\phi:E\otimes V\to E\otimes TX$ admits an $\struct{X}$--linear right inverse.

\end{remark}

\begin{lemma}
\label{thm:criterion}
Let $k$ be a field, $X$ a geometrically connected smooth projective curve over $k$, $(V,\phi)$ a Lie algebroid over $X$ and $E$ an indecomposable vector bundle over $X$.
\begin{enumerate}
\item 
\label{cri:1}If ${\rm Id}_E\notin \mathscr{I}_{E,V}$, then $E$ admits a $(V,\phi)$--connection.
\item 
\label{cri:2}If ${\rm Id}_E\in \mathscr{I}_{E,V}$, then $E$ admits a $(V,\phi)$--connection if and only if $E$ admits a usual connection.
\end{enumerate}
\end{lemma}
\begin{proof}
By Proposition~\ref{equi}, $E$ admits a $(V,\phi)$--connection if and only if $\at[V]{E}=0$. Since $\theta_V$ corresponds to $\at[V]{E}$ under the identification preceding \eqref{eq:theta-V}, and the Serre duality pairing is perfect, $\at[V]{E}=0$ if and only if $\theta_V=0$. By the commutative diagram \eqref{diag-1}, $\theta_V=\theta\circ\eta'_*$. Therefore
\begin{equation}
\label{eq:criterion-theta}
E\ \text{admits a }(V,\phi)\text{--connection}\iff\theta(\mathscr{I}_{E,V})=0 .
\end{equation}
\begin{enumerate}
    \item Suppose that ${\rm Id}_E\notin \mathscr{I}_{E,V}$, and let $a\in\mathscr{I}_{E,V}$. Since $\coh{0}{X}{\End{E}}$ is finite dimensional vector space over $k$, $a$ has a minimal polynomial $\mu\in k[t]$. If $\mu$ had two distinct monic irreducible factors, the Chinese remainder theorem would give an idempotent $e\neq0,{\rm Id}_E$ in $k[a]\cong k[t]/(\mu)\subset \coh{0}{X}{\End{E}}$. Then we can decompose $E=\Img{e}\oplus\Ker{e}$ into nonzero summands, contradicting the indecomposability of $E$. Thus $\mu=q^m$ for some monic irreducible $q\in k[t]$. If $q\neq t$, then $\mu(0)\neq0$, so $a$ is invertible and ${\rm Id}_E=a^{-1}a\in\mathscr{I}_{E,V}$, a contradiction. Hence $q=t$, so $a$ is nilpotent, and $\theta(a)=0$ by Lemma~\ref{lem:nilpotent}\eqref{eq:l1}. Therefore $\theta(\mathscr{I}_{E,V})=0$, and $E$ admits a $(V,\phi)$--connection by \eqref{eq:criterion-theta}.
    \item Suppose that ${\rm Id}_E\in \mathscr{I}_{E,V}$. Since $\mathscr{I}_{E,V}$ is an ideal, $\mathscr{I}_{E,V}=\coh{0}{X}{\End{E}}$, so, by \eqref{eq:criterion-theta}, $E$ admits a $(V,\phi)$--connection if and only if $\theta=0$. Since $\theta$ corresponds to $\mathrm{at}(E)$ under the identification preceding \eqref{eq:theta}, $\theta=0$ if and only if $\mathrm{at}(E)=0$, that is, if and only if $E$ admits a usual connection.
\end{enumerate}
\end{proof}

\begin{corollary}
\label{cor:nonsurjective}
Let $(V,\phi)$ be a Lie algebroid over $X$ whose anchor map $\phi$ is not surjective. Then every vector bundle over $X$ admits a $(V,\phi)$--connection.
\end{corollary}

\begin{proof}
By Remark~\ref{rem:1}\eqref{lem:sum}, we may assume that $E$ is indecomposable. Since anchor map is not surjective, ${\rm Id}_E\notin\mathscr{I}_{E,V}$ by Lemma~\ref{lem:nonsurj}, and hence $E$ admits a $(V,\phi)$--connection by Lemma~\ref{thm:criterion}(1).
\end{proof}
\begin{theorem}
\label{cor:criterion-general} Let $X$ be a geometrically connected smooth projective curve over a field $k$.
Let $(V,\phi)$ be a Lie algebroid over $X$, and let $E$ be a vector bundle over $X$ with Krull--Remak--Schmidt decomposition $E=\bigoplus_{i=1}^{n}E_i$. Set
\[
J\,:=\,\bigl\{\,i\in\{1,\ldots,n\}\;\big|\;{\rm Id}_{E_i}\in\mathscr{I}_{E_i,V}\,\bigr\}.
\]
Then $E$ admits a $(V,\phi)$--connection if and only if $E_i$ admits a usual connection for every $i\in J$.
\end{theorem}

\begin{proof}
By Remark~\ref{rem:1}\eqref{lem:sum}, $E$ admits a $(V,\phi)$--connection if and only if each $E_i$ does. For $i\notin J$, the bundle $E_i$ admits a $(V,\phi)$--connection by Lemma~\ref{thm:criterion}\eqref{cri:1} and for $i\in J$, $E_i$ admits a $(V,\phi)$--connection if and only if it admits a usual connection, by Lemma~\ref{thm:criterion}\eqref{cri:2}.
\end{proof}

\begin{corollary} In the same notations of Theorem~\ref{cor:criterion-general}, 
\begin{enumerate}
    \item if $J$ is an empty set, then $E$ always admits a $(V,\phi)$--connection.
    \item if $J=\{1, 2,\ldots,n\}$, then $E$ admits $(V,\phi)$--connection if and only if $E$ admits a usual connection.
\end{enumerate}

\end{corollary}

\begin{remark}
\label{rem:recover}
When $k$ is perfect, Proposition~\ref{prop:split} and Theorem~\ref{the:nonsplit} can also be deduced from Lemma~\ref{thm:criterion} and Theorem~\ref{cor:criterion-general}.
\end{remark}

\section{Lie algebroid connection preserving filtration}
\label{filt-V-conn}

Throughout this section, let $k$ be a field of arbitrary characteristic; in particular, $k$ is not assumed to be perfect. Let $X$ be a geometrically connected smooth projective curve over $k$.

In this section, we introduce the notion of generalized Lie algebroid connections and   answer Question~\ref{question:1}.

\subsection{Generalized Lie algebroid connection}
\label{gLac}
Let $(V,\phi)$ be a Lie algebroid over $X$, and let $w_U$ be a regular function on an open subset $U\subset X$.
A \emph{generalized Lie algebroid connection} on a vector bundle $E|_U\to U$ with weight $w_U$ is a differential operator
\begin{align}
\nabla_U:E|_U \longrightarrow (E\otimes V^{*})|_U
\end{align}
satisfying the identity
\begin{align}\label{eq:7.01}
\nabla_U(fs)
=
f\,\nabla_U(s)+w_U\,s\otimes d_V(f),
\end{align}
for all locally defined regular functions $f$ on $U$ and all local sections $s$ of $E|_U$.

Note that when $w_U=1$ in \eqref{eq:7.01}, the operator $\nabla_U$ defines a $(V|_U, \phi|_U)$--connection on $E|_U$. Furthermore, if $\phi\neq 0$, then $\nabla_U$ is $\mathcal O_U$--linear if and only if $w_U=0$.

More precisely, a generalized Lie algebroid connection on $E|_U$ is a pair
$(w_U,\nabla_U)$, where $w_U$ is a regular function on $U$ and $\nabla_U$ is a generalized
Lie algebroid connection with weight $w_U$.
If $(w_U,\nabla_U)$ and $(w'_U,\nabla'_U)$ are generalized Lie algebroid
connections on $E|_U$ and $h$ is a regular function on $U$, then
$(w_U+w'_U,\nabla_U+\nabla'_U)$ and $(hw_U,h\nabla_U)$ are again generalized Lie
algebroid connections. Therefore, the collection of generalized Lie algebroid
connections on $E|_U$ forms an $\mathcal{O}_X(U)$-module. Thus we get a sheaf
\begin{equation}
\label{eq:sheaf-GLC}
\mathcal{G}_V(E)
\end{equation}
of generalized Lie algebroid connections on a vector
bundle $E$ over $X$. Note that the sheaf $\mathcal{G}_V(E)$ is a coherent locally free sheaf whose sections over an
open subset $U\subseteq X$ are precisely the pairs $(w_U,\nabla_U)$ satisfying
\eqref{eq:7.01}.
The sheaf $\mathcal{G}_V(E)$ in \eqref{eq:sheaf-GLC} is also called  the
\emph{generalized Lie algebroid Atiyah bundle} of $E$. By construction,
$\mathcal{G}_V(E)$ fits into the following short exact sequence
\begin{align}
\label{ses1}
0
\longrightarrow
\operatorname{End}(E)\otimes V^{*}
\xrightarrow{\mu}
\mathcal{G}_V(E)
\xrightarrow{\varpi}
\mathcal O_X
\longrightarrow
0,
\end{align}
where $\mu$ sends
$\nabla_U\in\operatorname{End}(E)\otimes V^{*}$ to the pair $(0,\nabla_U)$, and $\varpi$ sends a locally defined generalized Lie algebroid connection $(w_U,\nabla_U)$ on $E|_U$ to the function $w_U$.

From the definition of $\mathcal{G}_V(E)$ it follows immediately that a
Lie algebroid connection on $E|_U$ is equivalent to a splitting of the
short exact sequence \eqref{ses1} over an open subset $U\subseteq X$.  More precisely, if
$$
\zeta : \mathcal O_U \longrightarrow \mathcal{G}_V(E)|_U
$$
is a splitting of \eqref{ses1} over $U$, i.e.
$
\varpi \circ \zeta = {\rm Id}_{\mathcal O_U},
$
then $\zeta(1)=(1,\nabla_U)$, where $\nabla_U$ is a Lie algebroid connection on $E|_U$.  Conversely, if $\nabla_U$ is a Lie algebroid connection on $E|_U$, then there exists a unique $\mathcal O_U$--linear homomorphism
$$
\zeta': \mathcal O_U \longrightarrow \mathcal{G}_V(E)|_U
$$
such that $\zeta'(1) = (1,\nabla_U)$ and $\varpi \circ \zeta'=  {\rm Id}_{\mathcal O_U}$.
Thus $\zeta'$ defines a splitting of \eqref{ses1} over $U$.
\subsection{Lie algebroid connection on filtered bundles} 
 
\begin{theorem}
\label{theo-filtr-preser}
    Let $(V,\phi)$ be a Lie algebroid over $X$ and 
\begin{align}\label{filter-2}
    0 = E_0 \subset E_1 \subset \cdots \subset E_{n-1} \subset E_n = E
\end{align}
be a filtration of a vector bundle $E$ on $X$ by subbundles, and let $\mathrm{End}^\mathcal{F}(E) \subset \mathrm{End}(E)$ be the subbundle defined by the sheaf of filtration preserving endomorphisms. Assume that each successive quotient $E_i/E_{i-1}$ admits a  $(V, \phi)$--connection $\nabla_i$ for all  $i = 1, 2,\ldots,n $, and
\begin{align}\label{condition}
\coh{0}{X}{(\End{E}/\mathrm{End}^{\mathcal{F}}(E)) \otimes \Omega^1_X \otimes V} = 0.
\end{align}

Then $E$ admits a $(V, \phi)$--connection $\nabla$ such that
\begin{enumerate}
    \item  $\nabla$ preserves each subbundle $E_i$ for $i = 1, 2,\ldots,n $, and 
\item the $(V, \phi)$--connection on $E_i/E_{i-1}$ induced by $\nabla$ coincides with $\nabla_i$ for all  $i = 1, 2,\ldots, n $.
\end{enumerate}
\end{theorem}

\begin{proof}
    Let $\mathcal{G}^{\mathcal{F}}_V(E) \subset \mathcal{G}_V(E)$ be the subsheaf whose sections over an open subset $U \subset X$ are filtration preserving generalized Lie algebroid connections, i.e., all pairs $(w_U,\nabla_U)$, where $w_U$ is a regular function on $U$ and
$\nabla_U : E|_U \longrightarrow (E\otimes V^{\ast })|_U$
is a generalized Lie algebroid connection with weight $w_U$ and
$
\nabla_U(E_i|_U)\subset (E_i\otimes V^{\ast})|_U
$
for all $i = 1, 2,\ldots,n $.  By restricting the maps in the short exact sequence \eqref{ses1} to the corresponding subbundles, we obtain the following short exact sequence:
\begin{equation}
\label{eq:ses2}
 0 \rightarrow \mathrm{End}^{\mathcal{F}}(E) \otimes V^* \xrightarrow{\mu'} 
 \mathcal{G}^{\mathcal{F}}_V(E)\xrightarrow{\varpi'} \mathcal{O}_X \to 0.
\end{equation}
Note that a splitting of the short exact sequence \eqref{eq:ses2} is equivalent to a filtration preserving $(V,\phi)$--connection on $E$.

Let 
\begin{equation}
\label{eq:gr-filt}
\mathrm{Gr}(E) = \bigoplus _{i=1}^n E_i/E_{i-1}
\end{equation}
be the graded vector bundle associated to the given filtration in \eqref{filter-2} of $E$ and let 
$\mathrm{End}(\mathrm{Gr}(E))^{\mathcal{F}}  = \bigoplus_{i=1}^n \mathrm{End}(E_i/E_{i-1})$ denote  the  sheaf of graded endomorphisms of $\mathrm{Gr}(E)$. Let 
\begin{equation}
\label{eq:sheaf-Gr}
\mathcal{G}^{\rm gr}_V(\mathrm{Gr}(E))
\end{equation}
denote the sheaf whose local sections are the generalized Lie algebroid connections on $\mathrm{Gr}(E)$ preserving the decomposition \eqref{eq:gr-filt}. Then, the sheaf $\mathcal{G}^{\rm gr}_V(\mathrm{Gr}(E))$ in \eqref{eq:sheaf-Gr} is a locally free coherent sheaf which fits into the following exact sequence
\begin{equation}
\label{eq:ses3}
  0 \rightarrow \mathrm{End}(\mathrm{Gr}(E))^{\mathcal{F}}\otimes V^* \xrightarrow{\mu''} \mathcal{G}^{\rm gr}_V(\mathrm{Gr}(E)) \xrightarrow{\varpi''} \mathcal{O}_X \to 0.
\end{equation}

By assumption, each successive quotient $E_i/E_{i-1}$ admits a $(V, \phi)$--connection $\nabla_i$ for all $i =1, 2,\ldots,n.$ Let 
\begin{equation}
\label{eq:gr-conn}
\nabla_{gr} = \bigoplus_{i=1}^n \nabla_i
\end{equation}
be the $(V, \phi)$--connection on $\mathrm{Gr}(E)$. Since $\nabla_{gr}$ preserves the graded decomposition, the short exact sequence \eqref{eq:ses3} splits. 

Moreover, observe that the short exact sequences in \eqref{eq:ses2} and \eqref{eq:ses3} fit into the following commutative diagram
\begin{equation}
\label{cd}
\begin{tikzcd}
& 0 \arrow[d] & 0 \arrow[d] \\
 & {\aleph}_0 \otimes V^{\ast} \arrow[r,equals] \arrow[d, ] & {\aleph}_0 \otimes V^{\ast}  \arrow[d, ]  \\
0 \arrow[r] & \text{End}^{\mathcal{F}}(E) \otimes V^* \arrow[r, "\mu'"] \arrow[d, "p_1"] & \mathcal{G}^{\mathcal{F}}_V(E)\arrow[r, "\varpi'"] \arrow[d, "p_2"] & \mathcal{O}_X \arrow[r] \arrow[d, equals] & 0 \\
0 \arrow[r] & \text{End}(\text{Gr}(E))^{\mathcal{F}} \otimes V^* \arrow[r, "\mu''"] \arrow[d] & \mathcal{G}^{\rm gr}_V(\mathrm{Gr}(E))  \arrow[r, "\varpi ''"] \arrow[d] & \mathcal{O}_X \arrow[r]  & 0 \\
& 0 & 0 
\end{tikzcd}
\end{equation}
where ${\aleph}_0$ is the sheaf of endomorphisms $a$ of $E$ such that $a(E_i)\subset E_{i-1}$ for all $i$, the maps $p_1$ and $p_2$ are the canonical projections sending a filtration preserving endomorphism (respectively, generalized Lie algebroid connection) of $E$ to the induced one on $\mathrm{Gr}(E)$, and it is clear that ${\aleph}_0 \otimes V^{\ast}$ is the kernel of $p_1$ and $p_2$ in \eqref{cd}.

Next, note that the $(V, \phi)$--connection $\nabla_{gr}$ on $\mathrm{Gr}(E)$ defines a splitting 
\begin{equation}
    \zeta_{gr}: \mathcal{O}_X \longrightarrow  \mathcal{G}^{\rm gr}_V(\mathrm{Gr}(E))
\end{equation}
by sending $1$ to $(1,\nabla_{gr})$ such that $\varpi''\circ \zeta_{gr} = {\rm Id}_{\mathcal{O}_X}$. Therefore,  by the commutativity of the diagram \eqref{cd}, we have a short exact sequence
\begin{equation}
\label{eq:seq4}
 0 \rightarrow {\aleph}_0 \otimes V^{\ast} \longrightarrow p_2^{-1}(\zeta_{gr}(\mathcal{O}_X))\xrightarrow{\varpi'} \mathcal{O}_X \to 0.
\end{equation}
Any splitting
$$
s:\mathcal O_X \longrightarrow p_2^{-1}\bigl(\zeta_{{gr}}(\mathcal O_X)\bigr)
$$
of the exact sequence \eqref{eq:seq4}, composed with the natural inclusion
$$
p_2^{-1}\bigl(\zeta_{gr}(\mathcal O_X)\bigr)
\hookrightarrow
\mathcal{G}^{\mathcal{F}}_V(E),
$$
yields a splitting of the exact sequence \eqref{eq:ses2}, and  the corresponding filtration preserving $(V, \phi)$--connection on $E$ projects under $p_2$ to
$$
\nabla_{{gr}}
=
\bigoplus_{i=1}^{n}\nabla_i,
$$
and therefore induces the prescribed Lie algebroid connections $\nabla_i$ on the
successive quotients $E_i/E_{i-1}$ for all $i=1,\ldots,n$. Now, the obstruction to the splitting of  exact sequence \eqref{eq:seq4} is the cohomology class (extension class)
 \begin{equation}
 \label{eq:coh-cl}
      \beta \in \coh{1}{X}{\HOM{\struct{X}}{\aleph_{0}\otimes V^{\ast}}} = \coh{1}{X}{ \aleph_{0}\otimes V^{\ast}}.
 \end{equation}
By Serre duality, we have 
\begin{equation}
    \coh{1}{X}{ \aleph_{0}\otimes V^{\ast}} = \coh{0}{X}{ \aleph_{0}^*\otimes V \otimes \Omega^1_X}^*,
\end{equation}
where $\aleph_{0}^{\ast} \simeq \End{E}/\mathrm{End}^{\mathcal{F}}(E)$.  Thus,  imposing the given  condition \eqref{condition}, it immediately follows that the cohomology class $\beta$ in \eqref{eq:coh-cl} vanishes.
     \end{proof}

\begin{remark}
\label{fil:remark}
With suitable choices of the Lie algebroid $(V,\phi)$, Theorem \ref{theo-filtr-preser} recovers the following known results:
\begin{enumerate}
    \item \cite[Corollary 2.2]{BH13}; If $k = \C$ and  $(V, \phi) = (TX, {\rm Id}_{TX})$ is the {\bf tangent Lie algebroid} as in Example \ref{exmp:1} \eqref{ex:1a}, then condition \eqref{condition} reduces to $$\coh{0}{X}{\End{E}/\mathrm{End}^\mathcal{F}(E)} = 0 .$$
\item \cite[Theorem 3.1]{BH14}; If $k = \C$ and $(V, \phi) = (TX(-\mathbb{S}) , \, \phi_S  )$ is a {\bf meromorphic Lie algebroid} on $X$ as in Example \ref{exmp:1} \eqref{ex:1b}, then condition \eqref{condition} becomes 
    $$\coh{0}{X}{\End{E}/\mathrm{End}^\mathcal{F}(E) \otimes \mathcal{O}_X(-\mathbb{S})} = 0 .$$ 
    \end{enumerate}
\end{remark}

\section*{Acknowledgements}
The authors would like to thank Indranil Biswas for useful discussions and suggestions. 
P.R.R. is supported by the UGC Senior Research Fellowship with reference no. 221610050074.
A.S. is partially supported by ANRF/ARGM/2025/000670/MTR.

\end{document}